\documentclass[11pt, reqno]{amsart}
\usepackage{amssymb,amsmath,amsfonts,latexsym,mathtools}
\usepackage{bm, enumerate}
\usepackage{graphicx}
\usepackage{color,soul}
\usepackage{hyperref}
\usepackage{dsfont}

\newcommand{\newsection}[1]{\setcounter{equation}{0} \section{#1}}
\newcommand{\tr}{\operatorname{tr}}
\newcommand{\adj}{\operatorname{adj}}
\newcommand{\ran}{\operatorname{ran}}
\newcommand{\rank}{\operatorname{rank}}

\newcommand{\col}[2]{\begin{pmatrix}#1\\#2\end{pmatrix}}

\newcommand{\norm}[1]{\lVert #1\rVert}

\newcommand{\Htwo}[1]{H^2_{#1}(\D)}

\newcommand{\Mtwo}{M_2(\C)}

\newcommand{\Pol}{\clp_2\bigl(\Mtwo[z]\bigr)}

\newcommand{\bea}{\begin{eqnarray}}
\newcommand{\eea}{\end{eqnarray}}

\newcommand{\clb}{\mathcal{B}}

\newcommand{\cle}{\mathcal{E}}
\newcommand{\clf}{\mathcal{F}}

\newcommand{\clh}{\mathcal{H}}
\newcommand{\clk}{\mathcal{K}}
\newcommand{\cll}{\mathcal{L}}

\newcommand{\clp}{\mathcal{P}}

\newcommand{\clt}{\mathcal{T}}

\newcommand{\D}{\mathbb{D}}

\newcommand{\C}{\mathbb{C}}
\newcommand{\Z}{\mathbb{Z}}
\newcommand{\z}{\bm{z}}

\def\textmatrix#1&#2\\#3&#4\\{\bigl({#1 \atop #3}\ {#2 \atop #4}\bigr)}
\def\dispmatrix#1&#2\\#3&#4\\{\left({#1 \atop #3}\ {#2 \atop #4}\right)}
\newcommand{\be}{\begin{equation}}
\newcommand{\ee}{\end{equation}}
\newcommand{\ben}{\begin{eqnarray*}}
\newcommand{\een}{\end{eqnarray*}}

\newcommand{\bi}{\begin{itemize}}
\newcommand{\ei}{\end{itemize}}
\newcommand{\diag}{\mbox{diag}}

\newtheorem{Theorem}{\sc Theorem}[section]
\newtheorem{Lemma}[Theorem]{\sc Lemma}
\newtheorem{Proposition}[Theorem]{\sc Proposition}
\newtheorem{Corollary}[Theorem]{\sc Corollary}
\newtheorem{Definition}[Theorem]{\sc Definition}
\newtheorem{Example}[Theorem]{\sc Example}

\newtheorem{Remark}[Theorem]{\sc Remark}

\newtheorem{Note}[Theorem]{\sc Note}
\newtheorem{Question}{\sc Question}
\newtheorem{ass}[Theorem]{\sc Assumption}
\newcommand{\bt}{\begin{Theorem}}
\def\beginlem{\begin{Lemma}}
\def\beginprop{\begin{Proposition}}
\def\begincor{\begin{Corollary}}
\def\begindef{\begin{Definition}}
\def\beginexamp{\begin{Example}}
\def\beginrem{\begin{Remark}}
\def\beginq{\begin{Question}}
\def\beginass{\begin{ass}}
\def\beginnote{\begin{Note}}
\newcommand{\et}{\end{Theorem}}
\def\endlem{\end{Lemma}}
\def\endprop{\end{Proposition}}
\def\endcor{\end{Corollary}}
\def\enddef{\end{Definition}}
\def\endexamp{\end{Example}}
\def\endrem{\end{Remark}}
\def\endq{\end{Question}}
\def\endass{\end{ass}}
\def\endnote{\end{Note}}

\begin{document}

\title[Isometric dilation of triple of $3\times 3$ matrices]{Isometric dilation of triple of $3\times 3$ matrices}

\author[S. Panja]{Samir Panja}
\address{Statistics and Mathematics Unit, Indian Statistical Institute, 8th Mile, Mysore Road, Bangalore, 560059, India}
\email{samirpanja\textunderscore pd@isibang.ac.in, panjasamir2020@gmail.com}


\begin{abstract}
In this article, we prove that every commuting triple of contractions on $\C^3$ admits isometric dilation. As a consequence we show that any commuting triple of contractions on $\C^3$ satisfies von Neumann inequality.
\end{abstract}

\maketitle

\section*{Notation}
\noindent
\begin{tabular}{@{}l@{\hspace{1.45em}}l@{}}
$\D,\ \mathbb T$ & Unit disc, unit circle\\
$M_n(\C),\ I_n$ & Complex matrices of order $n$ and their identity.\\
$D_A,\ \mathcal D_A$ & $(I-AA^*)^{1/2}$ and $\overline{\ran D_A}$, for a contraction $A$.\\
$\Htwo{\cle}$ & Hardy space with values in $\cle$.\\
$M_\Phi$ & Multiplication by the analytic function $\Phi$ on a Hardy space.\\
$\Z_+$ & The set $\{0,1,2,\ldots\}$.
\end{tabular}
\smallskip

\newsection{Introduction}
In the last century, one of the elegant results in operator theory, due to Sz.-Nagy and Foias (\cite{NF}), is that any contraction acting on a Hilbert space dilates to an isometry. That is, for a contraction $T$ acting on a Hilbert space $\clh$, there exists an isometry $V$ acting on a Hilbert space $\clk$ such that $\clh \subseteq \clk$  and 
\[ T^m = P_{\clh}V^m|_{\clh} \quad (m\in \Z_+).\]      
Generalizing this, Ando (\cite{Ando}) proved that for any pair of commuting contractions $(T_1, T_2)$ on $\clh$, there exists a pair of commuting isometries $(V_1, V_2)$ on $\clk$  such that $\clh \subseteq \clk$ and 
\[ T_1^{m_1} T_2^{m_2} = P_{\clh}V_1^{m_1} V_2^{m_2}|_{\clh} \quad ((m_1, m_2)\in \mathbb{Z}^2_+).\] 
The pair $(V_1,V_2)$ is called an isometric dilation of $(T_1,T_2)$.  However, further generalization of Ando's result for an $n$-tuples of commuting contractions $(n\ge 3)$ fails in general. By an isometric dilation of an $n$-tuple of commuting contractions $(T_1,\dots,T_n)$ on $\clh$ we mean an $n$-tuple of commuting isometries $(V_1,\ldots, V_n)$ on $\clk$ such that $\clh \subseteq \clk$ and 
\[T_1^{\alpha_1}\cdots T_n^{\alpha_n} = P_{\clh}V_1^{\alpha_1} \cdots V_n^{\alpha_n}|_{\clh},\]
for all $(\alpha_1,\ldots ,\alpha_n)\in \mathbb{Z}^n_+$. 

Parrott constructed triples that fail to have isometric dilation in \cite{Par}. In the Parrott's constraction, considered triples of commuting contractions are acting on Hilbert space of dimension at least four.
Choi and Davidson~\cite[Theorems~2.1 and~4.3]{CD} exhibited four
commuting contractions on $\C^3$ with no isometric dilation. They also proved that the triples of commuting contractions of the form $T_j=\gamma_jI+N_j$ with $N_j^2=0$ always has isometric dilation. They raised the following question for arbitrary triples of commuting contractions. 

\vspace{0.1cm}
\textit{ 
Whether does any triple of commuting contractions on $\C^3$ admit isometric dilation?}
\vspace{0.1cm}

In this article, we answer the question. We prove the following result:
\begin{Theorem}\label{thm:main}
Let $T=(T_1, T_2, T_3)\in \clb(\C^3)^3$ be a triple of commuting contractions on $\C^3$. Then there exists a Hilbert space $\clk$ and  a triple of commuting isometries $V=(V_1, V_2, V_3)\in \clb(\clk)^3$ such that 
\[T_1^{\alpha_1} T_2^{\alpha_2} T_3^{\alpha_3} = P_{\clh}V_1^{\alpha_1} V_2^{\alpha_2}  V_3^{\alpha_3}|_{\clh}\quad \big((\alpha_1,\alpha_2 ,\alpha_3)\in \mathbb{Z}^3_+\big).\]
\end{Theorem}
 As consequence we prove that any triple of commuting contractions on $\C^3$ satisfies von Neumann inequality (see Corollary below).
Note that Knese (~\cite[Theorem~1.2]{Knese}) proved the scalar von Neumann inequality for every commuting tuple of  contractions on $\C^3$.

\newsection{Preliminaries}
In this section, we prove all the background results to prove our main theorem.
We denote $M_2(\C)[z]$ the set of all polynomials with coefficients from $M_2(\C)$.
Here $M_2(\C)$ is space of all matrices of order $2$ over the filed $\C$.

Let $F\in M_2(\C)[z]$ with $\deg F \leq 2$. Assume that for $F_0, F_1, F_2\in M_2(\C)$, $F$ has the form 
\[F(z)=F_0+zF_1+z^2F_2.\]
We consider degree-two reflection of $F$, denoted by $F^\sharp$ and defined by 
\[
F^\sharp(z)= z^2F(1/\bar z)^*
 =z^2\left(F_0^*+z^{-1}F_1^*+z^{-2}F_2^*\right)
 =F_2^*+zF_1^*+z^2F_0^* \quad (z\neq 0),
\]
and 
\[F^\sharp(0)=F_2^*.\]
Note that the reflection always uses degree two, including for a
polynomial of degree zero or one, that is, for constant $F=F_0$, $F^\sharp(z)=z^2F_0^*$, and for $F(z)=F_0+zF_1 $, $F^\sharp(z)=zF_1^*+z^2F_0^*$.
We denote 
\[\clp_2\Big(M_2(\C)[z]\Big):=\Big \{ F\in M_2(\C)[z]: \deg F\leq 2\Big\}.\]
Now observe that the map 
\[\clf: \clp_2\Big(M_2(\C)[z]\Big) \to \clp_2\Big(M_2(\C)[z]\Big)\quad \text{defined by}\quad F\mapsto F^\sharp.\]
Then  $\clf$ is a conjugate-linear involution, that is,
\[
(aF+bG)^\sharp=\bar a F^\sharp+\bar bG^\sharp,
\qquad
(F^\sharp)^\sharp=F.
\]
Consequently, fixed points of $\clf$ form a real vector space. 
Now let $F(z)=F_0+zF_1+z^2F_2$. Then comparing coefficients gives
\[
F^\sharp=F
\quad\Longleftrightarrow\quad
F(z)=F_0+zF_1+z^2F_0^*,\qquad F_1=F_1^*.
\]
Now impose $\operatorname{tr}F=0$. This means the scalar polynomial $\operatorname{tr}F(z)$ vanishes identically, so each of its coefficients is zero. Thus $F_0$ is complex traceless and $F_1$ is Hermitian traceless. Explicitly,
\[
F_0=\begin{pmatrix}a&b\\ c&-a\end{pmatrix},
\qquad
F_1=\begin{pmatrix}t&w\\ \bar w&-t\end{pmatrix},
\]
where $a,b,c,w\in \C$ and $t\in \mathbb R$. Hence $F_0$ contributes six real parameters and $F_1$ contributes three.  the space has real dimension nine.
We denote
\[\clt_0:=\Big \{F\in \clp_2\Big(M_2(\C)[z]\Big): \tr F=0 \text{ and } F^\sharp =F\Big\}.\]

Summarizing the above discussion we have the following result.
\begin{Lemma}
$\clt_0$ forms a real vector space of dimension nine.
\end{Lemma}

Let $\lambda\in \D$ and let $v\in \C^2$ be a non-zero vector in $\C^2$.  Let $F\in \clt_0$ such that $v^* F(\lambda)\in \C V^*$. Thus there is a $\kappa\in\C$ with $v^*F(\lambda)=\kappa v^*$. Multiplying by $v$ on the right gives
\[
 v^* F(\lambda)v=\kappa \,v^*v=\kappa \|v\|^2,\qquad
 \kappa=\frac{v^*F(\lambda)v}{\|v\|^2}.
\]
 Now we set $e=v/\|v\|$ and choose a unit vector $w$ perpendicular to $e$. Observe that the first row of the matrix of $F(\lambda)$ with respect to the orthonormal basis $(e,w)$, is
$(e^*F(\lambda)e,e^*F(\lambda) w)=(\kappa,0)$. Since $\tr F(\lambda)=0$, so its second diagonal entry equals $-\kappa$. Consequently, with respect to the orthonormal basis $(e,w)$, there exists $c\in \C$ such that
\[
 F(\lambda)=\begin{pmatrix}\kappa&0\\c&-\kappa\end{pmatrix},\qquad
 F(\lambda)^2=\begin{pmatrix}\kappa^2&0\\c\kappa-\kappa c&\kappa^2\end{pmatrix}
    =\kappa^2 I_2 .
\] 
In particular,
\[
                  \tr\big(F(\lambda)^2\big)=2\kappa^2 .
\]

Now we define for fix $\lambda\in \D$ and non-zero vector $v\in \C^2$,
\[\kappa: \clt_0\to \C\quad \text{by}\quad \kappa(F)=\frac{v^*F(\lambda)v}{\|v\|^2}.\]
Then $\kappa$ is real-linear function.

\begin{Lemma}\label{lem:space}
Let $\lambda_1,\lambda_2,\lambda_3$ be distinct points of $\D$ and let
$v_1,v_2,v_3\in\C^2$ be nonzero. Then the real vector space
\begin{align}\label{eq:L}
 \cll=\{F\in\clt_0 : v_k^* F(\lambda_k)\in\C v_k^*
                         \text{ for } k=1,2,3\}
\end{align}
has real dimension three.
\end{Lemma}

\begin{proof}
For each $k$, we choose a nonzero $w_k\in\C^2$ such that $v^*_k w_k=0$.
We define a real-linear map on $\cll$
\[
 \Phi:\clt_0\longrightarrow\C^3,\qquad
 \Phi(F)=\bigl(v_1^*F(\lambda_1), v_2^*F(\lambda_2),v_3^*F(\lambda_3)v_k\bigr).
\]
It is easy to show that $\cll=\text{Ker }\Phi$. Therefore by rank-nullity, $\dim_{\mathbb R}\cll\ge 9-6=3$.

Now we prove the reverse inequality. We define for fix $\lambda_k\in \D$ and non-zero vector $v_k\in \C^2$,
\[\kappa_k: \clt_0\to \C\quad \text{by}\quad \kappa_k(F)=\frac{v_k^*F(\lambda_k)v_k}{\|v_k\|^2}.\]
By the above discussion, $\kappa_k$ is real-linear function and 
\begin{align}\label{eq_trace}
\operatorname{tr}(F(\lambda_k)^2)=2\kappa_k(F)^2
\end{align}
Set
\[
 p(z)=\prod_{j=1}^3(z-\lambda_j),\qquad
 q(z)=\prod_{j=1}^3(1-\overline{\lambda_j}z).
\]
The zeros of $p$ are simple and $q$ has no zeros on
$\overline{\D}$. Thus using \eqref{eq_trace}, the residue theorem gives
\begin{align}\label{eq_resdule}
 \sum_{k=1}^3\frac{\kappa_k(F)^2}{p'(\lambda_k)q(\lambda_k)}
 =\frac{1}{2\pi i}\int_{|z|=1}
   \frac{\operatorname{tr}(F(z)^2)}{2p(z)q(z)}\,dz .
\end{align}
On the other hand, for $\zeta\in \mathbb T$ $q(\zeta)=\zeta^3\overline{p(\zeta)}$ and
$F(\zeta)=\zeta^2F(\zeta)^*$ since $F^\sharp=F$. Consequently,
$\operatorname{tr}(F(\zeta)^2)=\zeta^2\|F(\zeta)\|_{1}^2$,
where $\|A\|_{1}^2=\operatorname{tr}(A^*A)$.
From \eqref{eq_resdule}, we have
\begin{align}\label{eq_resdule_1}
    \sum_{k=1}^3\frac{\kappa_k(F)^2}{p'(\lambda_k)q(\lambda_k)}
 =\frac{1}{4\pi}\int_0^{2\pi}
   \frac{\|F(e^{it})\|_1^2}{|p(e^{it})|^2}\,dt .
\end{align}
The integral is strictly positive for $F\ne0$, since a nonzero
matrix polynomial cannot vanish on the entire unit circle. 
Consider the real-linear map
\[
 \Psi:\cll\longrightarrow\mathbb R^3,\qquad
 \Psi(F)=\bigl(\operatorname{Re}(c_k\kappa_k(F))\bigr)_{k=1}^3,
\]
where $c_k\in\C$ with $c_k^2=1/(p'(\lambda_k)q(\lambda_k))$.
If $\Psi(F)=0$, each $c_k\kappa_k(F)$ is purely imaginary. Hence
\[
 \sum_{k=1}^3\frac{\kappa_k(F)^2}{p'(\lambda_k)q(\lambda_k)}
 =-\sum_{k=1}^3|c_k\kappa_k(F)|^2\le0,
\]
thus, by the identity \eqref{eq_resdule_1}, $F=0$. This shows that $\Psi$ is injective,
so $\dim_{\mathbb R}\cll\le3$. This completes the proof.
\end{proof}

First we consider that $T=(T_1,T_2,T_3)$ is a
commuting triple on $\C^3$ satisfying
\begin{equation}\label{eq:normal}
 \norm{T_1}=\norm{T_2}=\norm{T_3}=1,\qquad
 \sigma(T_1)=\{\lambda_1,\lambda_2,\lambda_3\}\subset\D,
 \qquad \lambda_k\ne\lambda_\ell\quad(k\ne\ell).
\end{equation}
Since the eigenspaces of $T_1^*$ are one-dimensional and invariant
under $T_2^*,T_3^*$, there is a basis $x_1,x_2,x_3$ such that
\begin{equation}\label{eq:eigen}
 T_1^*x_k=\bar\lambda_k x_k,\qquad
 T_j^*x_k=\bar\mu_{jk}x_k\quad(j=2,3).
\end{equation}

It is clear that each $T_i$ has a singular value equal to one. Hence
$\rank(I-T_iT_i^*)\leq2$. 

Now we consider $E_i\colon\C^3\to\C^2$ defined by
\begin{equation}\label{eq:defect}
 E_i^*E_i=I-T_iT_i^*\qquad(1\leq i\leq3).
\end{equation}
 Set $v_k=E_1x_k$. Then
\begin{equation}\label{eq:gram}
 v_k^*v_\ell=(1-\lambda_k\bar\lambda_\ell)x_k^*x_\ell.
\end{equation}
In particular, 
\begin{align}
\norm{v_k}^2=\big(1-|\lambda_k|^2\big)\norm{x_k}^2>0.
\end{align}
Fix $j\in\{2,3\}$, we define $X_j,Y_j\colon\C^3\to\C^2\oplus\C^2$
by
\begin{equation}\label{eq:XY}
 X_jh=\col{E_1T_j^*h}{E_jh},\qquad
 Y_jh=\col{E_1h}{E_jT_1^*h}.
\end{equation}
A easy computation (see \cite{DS}) implies that the map
\[
V_j:\operatorname{ran}X_j
\longrightarrow\operatorname{ran}Y_j
\]
defined by
\[
V_j(X_jh)=Y_jh,\qquad h\in\mathbb C^3,
\]
is a well-defined surjective isometry between
two subspaces of $\mathbb C^4$.
Moreover, since
\[
\dim\operatorname{ran}X_j
=\dim\operatorname{ran}Y_j\leq3,
\]
the isometry $V_j$ admits a unitary
extension to $\mathbb C^4$.

\begin{Lemma}\label{lem:family}
With the above notation, we fix $j\in\{2,3\}$. Let $X_j,Y_j\colon\mathbb C^3\to\mathbb C^4$
be linear maps satisfying
\[
  \|X_jh\|=\|Y_jh\|\qquad(h\in\mathbb C^3).
\]
Then $V_j(X_jh)=Y_jh$ defines a surjective isometry from
$\operatorname{ran}X_j$ onto $\operatorname{ran}Y_j$.
There exist a rank-three partial isometry $W_{j,0}$ on
$\mathbb C^4$ and unit vectors
$u\in(\operatorname{ran}X_j)^\perp$,
$v\in(\operatorname{ran}Y_j)^\perp$ such that, for every
$\tau\in\mathbb T$, the operator
\[
  W_{j,\tau}=W_{j,0}+\tau vu^*
\]
is a unitary extension of $V_j$ satisfying
\begin{equation}\label{eq:family}
  W_{j,\tau}X_j=Y_j,\qquad \det W_{j,\tau}=-\tau .
\end{equation}
Here $vu^*$ denotes the rank-one operator $x\mapsto(u^*x)v$.
\end{Lemma}

\begin{proof}
Let
\[
  r:=\dim\operatorname{ran}X_j=\dim\operatorname{ran}Y_j\leq 3.
\]
We choose an orthonormal basis $e_1,\ldots,e_r$ of
$\operatorname{ran}X_j$ and set $f_k=V_je_k$ for $1\leq k\leq r$.
Then $f_1,\ldots,f_r$ form an orthonormal basis of
$\operatorname{ran}Y_j$. We extend these two systems to orthonormal
bases $e_1,\ldots,e_4$ and $f_1,\ldots,f_4$ of $\mathbb C^4$.
Put
\[
  \mathcal M=\operatorname{span}\{e_1,e_2,e_3\},\qquad
  \mathcal N=\operatorname{span}\{f_1,f_2,f_3\}.
\]
Define $W_{j,0}e_k=f_k$ for $1\leq k\leq3$ and $W_{j,0}e_4=0$.
Thus $W_{j,0}$ is a partial isometry with initial space
$\mathcal M$ and final space $\mathcal N$. Since $r\leq3$, it
agrees with $V_j$ on $\operatorname{ran}X_j$.
The remaining directions are $\mathcal M^\perp=\mathbb Ce_4$ and
$\mathcal N^\perp=\mathbb Cf_4$. Set $u=e_4$, $v_0=f_4$, and
$\widehat W=W_{j,0}+v_0u^*$. The operator $\widehat W$ maps
$e_k$ to $f_k$ for $1\leq k\leq4$, so it is unitary.

To normalize the determinant, let $\delta=\det\widehat W\in\mathbb T$
and choose
$v=-\overline{\delta}\,v_0$. For each $\tau\in\mathbb T$ we have
\[
  W_{j,\tau}=W_{j,0}+\tau vu^*
  =\widehat W\bigl(I-uu^*-\tau\overline{\delta}\,uu^*\bigr),
\]
since $\widehat Wu=v_0$ and
$\widehat W(I-uu^*)=W_{j,0}$.
Relative to $\mathbb C^4=\mathcal M\oplus\mathbb Cu$, the second
factor is $I_{\mathcal M}\oplus(-\tau\overline{\delta})I_{\mathbb Cu}$.
It is unitary and fixes every vector in $\operatorname{ran}X_j$.
Hence $W_{j,\tau}$ is unitary, agrees with $V_j$ on its domain,
and satisfies
\[
  \det W_{j,\tau}
  =\delta(-\tau\overline{\delta})=-\tau .
\]
In particular, $W_{j,1}u=v$ and $W_{j,1}|_{\mathcal M}
=W_{j,0}|_{\mathcal M}$. It follows that
\[
W_{j,\tau}=W_{j,1}(I-uu^*+\tau uu^*).
\]
\end{proof}

For simplicity, we fix $j\in\{2,3\}$ and suppress the index $j$.
Let
\begin{equation}\label{eq:transfer}
 \Phi_\tau(z)=A_\tau+zB_\tau(I-zD_\tau)^{-1}C_\tau
\end{equation}
be the transfer function of the unitary 
\begin{equation}\label{eq:transfer}
 W_\tau=\begin{pmatrix}A_\tau&B_\tau\\ C_\tau&D_\tau\end{pmatrix}.
\end{equation}

\begin{Lemma}\label{lem:inner}
The function $\Phi_{j,\tau}$ is rational, analytic on a neighborhood
of $\overline{\D}$ after removal of singularities, contractive on $\D$ and
unitary on $\mathbb T$. Moreover,
\begin{equation}\label{eq:interpolation}
 \Phi_{j,\tau}(\lambda_k)^*d_k=\bar\mu_{jk}d_k
 \quad(1\leq k\leq3,\ j=2,3,\ \tau\in\mathbb T).
\end{equation}
\end{Lemma}

\begin{proof}
Omit the parameter temporarily. For $w\in\C^2$ and
$y=(I-zD)^{-1}Cw$, the equation $Cw+zDy=y$ gives
\[
 W\col{w}{zy}=\col{\Phi(z)w}{y}.
\]
Equality of the two squared norms yields
\begin{equation}\label{eq:energy}
 \norm{w}^2-\norm{\Phi(z)w}^2=(1-|z|^2)\norm{y}^2 .
\end{equation}
This proves contractivity in the disc. At any $\zeta\in\mathbb T$ where
$I-\zeta D$ is invertible, it also proves that $\Phi(\zeta)$
is an isometry of $\C^2$ onto itself. The exceptional set is finite,
since $\det(I-zD)$ is a polynomial with constant term one.
No bounded rational entry can have a pole on $\mathbb T$, as is seen by
approaching a putative pole radially from $\D$. Removing the
singularities and taking limits gives unitarity on the whole circle. Now put $y_k=E_jx_k$. Equations \eqref{eq:eigen} and
\eqref{eq:family} give $W^*Y_jx_k=X_jx_k$, or
\[
 \begin{pmatrix}A^*&C^*\\B^*&D^*\end{pmatrix}
 \col{d_k}{\bar\lambda_k y_k}=\col{\bar\mu_{jk}d_k}{y_k}.
\]
The second row gives
$y_k=(I-\bar\lambda_kD^*)^{-1}B^*d_k$.
Substitution in the first row gives
\[
 \bigl(A^*+\bar\lambda_kC^*(I-\bar\lambda_kD^*)^{-1}B^*\bigr)d_k
   =\bar\mu_{jk}d_k,
\]
which is \eqref{eq:interpolation}. This completes the proof.
\end{proof}

 Define
\begin{equation}\label{eq:NK}
 p_\tau(z)=\det(I-zD_\tau),\qquad
 N_\tau=p_\tau\Phi_\tau,\qquad
 K_\tau=N_\tau-\tfrac12(\tr N_\tau)I_2 .
\end{equation}

\begin{Proposition}\label{prop:reflection}
There are traceless $L_j\in\Pol$, $j=2,3$, such that
\begin{equation}\label{eq:linear}
 K_{j,\tau}=L_j+\tau L_j^\sharp\qquad(\tau\in\mathbb T).
\end{equation}
\end{Proposition}

\begin{proof}
First we verify the two degree bounds. For $1\leq r,s\leq2$, denote
the $r$-th row of $B$ by $B_{r,:}$ and the $s$-th column of $C$
by $C_{:,s}$. The block determinant formula gives
\begin{equation}\label{eq:bordered}
 (N_\tau(z))_{rs}=
 \det\begin{pmatrix}
 (A_\tau)_{rs}&-z(B_\tau)_{r,:}\\
 (C_\tau)_{:,s}&I-zD_\tau
 \end{pmatrix}.
\end{equation}
Indeed, taking the Schur complement of $I-zD_\tau$ gives the
$(r,s)$ entry of $\Phi_\tau$, multiplied by $p_\tau$.
Only the last two columns depend on $z$, each affinely.
For fixed $z$ the matrix in \eqref{eq:bordered} is obtained by
selecting rows and columns of
\[
 W_\tau\diag(I_2,-zI_2)+\diag(0_2,I_2).
\]
Its coefficient of $\tau$ has rank at most one by
Lemma~\ref{lem:family}. Any determinant term using two columns of that
coefficient vanishes. Thus $N_\tau$, and hence $K_\tau$, is
polynomial of degree at most two in $z$ and affine in $\tau$.
Write $K_\tau=L+\tau M$, where both $L$ and $M$ are traceless.
Next we determine $M$. Omit $\tau$ on the blocks of $W_\tau$.
Unitarity gives the identity
\begin{equation}\label{eq:blockdet}
 W_\tau^*\begin{pmatrix} A&-zB\\ C&I-zD\end{pmatrix}
 =\begin{pmatrix}I&C^*\\0&D^*-zI\end{pmatrix}.
\end{equation}
The determinant of the second matrix on the left is
$p_\tau(z)\det\Phi_\tau(z)$ by the Schur complement.
Since $D$ has order two,
$\det(D^*-zI)=\det(zI-D^*)=p_\tau^\sharp(z)$.
Taking determinants in \eqref{eq:blockdet} gives
\begin{equation}\label{eq:detphi}
 p_\tau(z)\det\Phi_\tau(z)=(\det W_\tau)p_\tau^\sharp(z).
\end{equation}

For $\zeta\in\mathbb T$ with $p_\tau(\zeta)\ne0$, unitarity on the circle
and \eqref{eq:detphi} yield
\begin{align*}
 N_\tau^\sharp(\zeta)
 &=p_\tau^\sharp(\zeta)\Phi_\tau(\zeta)^{-1}\\
 &=(\det W_\tau)^{-1}p_\tau(\zeta)
       \det\Phi_\tau(\zeta)\,\Phi_\tau(\zeta)^{-1}\\
 &=(\det W_\tau)^{-1}\adj N_\tau(\zeta).
\end{align*}
The last equality uses $\adj(cA)=c\adj A$ in order two.
Both sides are polynomials, so the identity holds on $\C$.
For a matrix $N$ of order two,
$\adj N=(\tr N)I_2-N$. Its traceless part is therefore
$-\bigl(N-\tfrac12(\tr N)I_2\bigr)$.
Taking traceless parts commutes with reflection, and it follows that
\begin{equation}\label{eq:Ksharp}
 K_\tau^\sharp=-(\det W_\tau)^{-1}K_\tau=\bar\tau K_\tau .
\end{equation}
Here the minus sign in $\det W_\tau=-\tau$ has cancelled the sign
from the adjugate. Substituting $K_\tau=L+\tau M$ gives
\[
 L^\sharp+\bar\tau M^\sharp=\bar\tau L+M\qquad(\tau\in\mathbb T).
\]
Taking $\tau=1,-1$ and adding gives $M=L^\sharp$.
By restoring $j$ we prove \eqref{eq:linear}.
\end{proof}

\begin{Proposition}\label{prop:choice}
Under \eqref{eq:normal} there are $\tau_2,\tau_3\in\mathbb T$ such that
\[
 \Phi_{2,\tau_2}(z)\Phi_{3,\tau_3}(z)
 =\Phi_{3,\tau_3}(z)\Phi_{2,\tau_2}(z)\qquad(z\in\D).
\]
\end{Proposition}

\begin{proof}
Take $\cll$ from \eqref{eq:L} for the data in \eqref{eq:gram}.
For each $j=2,3$, define a real-linear map
\[
 H_j(a)=aL_j+\bar a L_j^\sharp\qquad(a\in\C).
\]
It is fixed by reflection and traceless. For $a\ne0$,
Proposition~\ref{prop:reflection} gives
\begin{equation}\label{eq:phase}
 H_j(a)=a K_{j,\bar a/a}.
\end{equation}
Taking adjoints in \eqref{eq:interpolation} shows that
$d_k^*\Phi_{j,\tau}(\lambda_k)=\mu_{jk}d_k^*$.
After multiplication by the denominator and removal of the trace,
\[
 d_k^*K_{j,\tau}(\lambda_k)=
 \left(p_{j,\tau}(\lambda_k)\mu_{jk}
 -\tfrac12\tr N_{j,\tau}(\lambda_k)\right)d_k^*.
\]
Thus $H_j(a)\in\cll$ for $a\ne0$ and also for $a=0$. Consider the map of real vector spaces
\begin{equation}\label{eq:realmap}
 \mathcal A\colon\C^2\longrightarrow\cll,\qquad
 \mathcal A(a,b)=H_2(a)-H_3(b).
\end{equation}
Its domain has real dimension four and its target has real dimension
three by Lemma~\ref{lem:space}. Choose $(a,b)\ne(0,0)$ in its kernel.
If $ab\ne0$, take $\tau_2=\bar a/a$ and $\tau_3=\bar b/b$.
By \eqref{eq:phase}, $aK_{2,\tau_2}=bK_{3,\tau_3}$ as polynomials.
Their pointwise commutator vanishes. In fact,
\[
 [\Phi_{2,\tau_2}(z),\Phi_{3,\tau_3}(z)]
 =\frac{[K_{2,\tau_2}(z),K_{3,\tau_3}(z)]}
 {p_{2,\tau_2}(z)p_{3,\tau_3}(z)}=0,
\]
because scalar multiples of the identity commute with every matrix
and both denominators are nonzero on $\D$.
If $a=0$, then $b\ne0$ and $K_{3,\bar b/b}\equiv0$.
The third symbol is a scalar function times $I_2$, and every
$\tau_2\in\mathbb T$ works. If $b=0$, the second symbol is scalar for
$\tau_2=\bar a/a$, and $\tau_3$ is arbitrary.
\end{proof}

\newsection{Proof of the main theorem}
In this section, we prove our main theorem.
\begin{Theorem}\label{thm:model}
Let
 $T=(T_1,T_2,T_3)$ be a
commuting triple on $\C^3$ satisfying
\begin{equation}
 \norm{T_1}=\norm{T_2}=\norm{T_3}=1,\qquad
 \sigma(T_1)=\{\lambda_1,\lambda_2,\lambda_3\}\subset\D,
 \qquad \lambda_k\ne\lambda_\ell\quad(k\ne\ell).
\end{equation}
Then there are commuting rational inner functions
$\Phi_2,\Phi_3$ of order two and an isometry
$\Pi\colon\C^3\to\Htwo{\C^2}$ such that
\begin{equation}\label{eq:model}
 \Pi T_1^*=M_z^*\Pi,\qquad
 \Pi T_2^*=M_{\Phi_2}^*\Pi,\qquad
 \Pi T_3^*=M_{\Phi_3}^*\Pi .
\end{equation}
\end{Theorem}

\begin{proof}
Use Proposition~\ref{prop:choice} to fix the symbols, and put
\begin{equation}\label{eq:Pi}
 (\Pi h)(z)=E_1(I-zT_1^*)^{-1}h
           =\sum_{n\geq0}z^n E_1T_1^{*n}h .
\end{equation}
For each $N\geq0$, \eqref{eq:defect} gives
\begin{align*}
 \sum_{n=0}^N\norm{E_1T_1^{*n}h}^2
 &=\sum_{n=0}^N\bigl(\norm{T_1^{*n}h}^2-\norm{T_1^{*(n+1)}h}^2\bigr)\\
 &=\norm h^2-\norm{T_1^{*(N+1)}h}^2 .
\end{align*}
The last term tends to zero since $T_1$ is pure. This proves that
$\Pi$ is an isometry. Removing the first Taylor coefficient and
shifting down in \eqref{eq:Pi} gives $M_z^*\Pi=\Pi T_1^*$.
For $j=2,3$, use $\Pi x_k=k_{\lambda_k}d_k$ to compute
\[
 M_{\Phi_j}^*\Pi x_k
 =k_{\lambda_k}\Phi_j(\lambda_k)^*d_k
 =\bar\mu_{jk} k_{\lambda_k}d_k=\Pi T_j^*x_k .
\]
The $x_k$ form a basis, so \eqref{eq:model} follows. This complets the proof.
\end{proof}

The following results are easy to prove. However we record as lemmas for future references.  
\begin{Lemma}\label{lem:permanent}
For triples on a fixed finite-dimensional Hilbert space $\clh$,
the property of admitting isometric dilation is closed
under coordinatewise operator-norm limits. It is also preserved by
\[
 (T_1,T_2,T_3)\longmapsto(t_1T_1,t_2T_2,t_3T_3),
 \qquad t_1,t_2,t_3\in\overline{\D} .
\]
\end{Lemma}
\begin{Lemma}\label{lem:generic}
Every commuting triple of strict contractions on $\C^3$ is a
coordinatewise norm limit of commuting triples $R$ with
$0<\norm{R_j}<1$ for which
\[
 A_j=\frac{R_j}{\norm{R_j}}\qquad (1\leq j\leq3)
\]
satisfy \eqref{eq:normal}.
\end{Lemma}
Now from Theorem \ref{thm:model}, Lemma \ref{lem:permanent}, and Lemma \ref{lem:generic}, we have the following theorem which is our main result.
\begin{Theorem}
Let $T=(T_1, T_2, T_3)\in \clb(\C^3)^3$ be a triple of commuting contractions on $\C^3$. Then there exists a Hilbert space $\clk$ and  a triple of commuting isometries $V=(V_1, V_2, V_3)\in \clb(\clk)^3$ such that 
\[T_1^{\alpha_1} T_2^{\alpha_2} T_3^{\alpha_3} = P_{\clh}V_1^{\alpha_1} V_2^{\alpha_2}  V_3^{\alpha_3}|_{\clh}\quad \big((\alpha_1,\alpha_2 ,\alpha_3)\in \mathbb{Z}^3_+\big).\]
\end{Theorem}

As a consequence we prove the von Neumann inequlity.
\begin{Corollary}\label{cor:complete}
Let $T=(T_1, T_2, T_3)\in \clb(\C^3)^3$ be a triple of commuting contractions on $\C^3$. Then for all $p\in \C[z_1, z_2, z_3]$,
\[\|p(T)\|\leq \sup_{\z\in \overline{\D}^3}|p(\z)|.\]
\end{Corollary}

\vspace{0.1in} \noindent\textbf{Conflict of interest:}
The author states that there is no conflict of interest. No data sets were generated or analyzed during the current study.

\vspace{0.1in} \noindent\textbf{AI Disclosure:}
 The author acknowledges the use of large language models (LLMs)
as assistive tools to explore proof strategies, survey the relevant literature. 
The authors accept full responsibility for the correctness of the mathematical arguments, the accuracy of the references, and the content of the final text.

\vspace{0.1in} \noindent\textbf{Acknowledgement:}
The author's research is supported by NBHM Postdoctoral Fellowship No. 0204/27/(26)/2023/R\&D- II/11926.

\bibliographystyle{amsplain}

\end{document}